\documentclass[a4paper,UKenglish,cleveref,thm-restate]{lipics-v2021}

\usepackage{ebproof}
\usepackage{tikz-cd}
\usepackage{mathtools}
\usepackage{quiver}
\usepackage{stmaryrd}
\usepackage{anyfontsize}
\allowdisplaybreaks
\usetikzlibrary{nfold}

\hideLIPIcs

\newtheorem*{axiom}{Axiom}

\newcommand{\mc}[1]{\mathcal{#1}}
\newcommand{\mb}[1]{\mathbf{#1}}
\newcommand{\mbb}[1]{\mathbb{#1}}
\newcommand{\gn}[1]{\ulcorner #1 \urcorner}
\newcommand{\mr}[1]{\mathrm{#1}}
\newcommand{\mf}[1]{\mathfrak{#1}}
\newcommand{\ms}[1]{\mathsf{#1}}
\newcommand{\bx}{\Box}
\newcommand{\nt}{\Rightarrow}
\newcommand{\op}{^{\mathrm{op}}}
\newcommand{\gr}[2]{[#1|#2]}
\newcommand{\ov}[1]{\overline{#1}}
\newcommand{\ovs}[1]{\ov{\ms{#1}}}
\newcommand{\buq}[2]{\forall #1\!\!<\!\!#2\mathpunct{.}}
\newcommand{\beq}[2]{\exists #1\!\!<\!\!#2\mathpunct{.}}

\newcommand{\ld}[2]{\lambda #1\!\in\!\!#2\mathpunct{.}}
\newcommand{\fa}[2]{\forall #1\!\in\!#2\mathpunct{.}}
\newcommand{\ex}[2]{\exists #1\!\in\!#2\mathpunct{.}}
\newcommand{\ldb}{\llbracket}
\newcommand{\rdb}{\rrbracket}
\newcommand{\ass}[1]{\left\ldb #1 \right\rdb} 

\newcommand{\set}[1]{\lbrace\,#1\,\rbrace}
\newcommand{\pair}[1]{\left\langle#1\right\rangle}
\newcommand{\scomp}[2]{\left\lbrace\,#1\,\middle\vert\,#2\,\right\rbrace}
\newcommand{\surj}{\twoheadrightarrow}

\newcommand{\hook}{\hookrightarrow}
\newcommand{\qsi}[1]{\tilde{#1}}
\newcommand{\fland}{\mathbin{\dot\wedge}}
\newcommand{\eff}{\Leftrightarrow}
\newcommand{\dneg}{\neg\neg}
\newcommand{\eq}{\leftrightarrow}

\newcommand{\id}{\mathrm{id}}
\newcommand{\dom}{\operatorname{dom}}
\newcommand{\cod}{\operatorname{cod}}

\newcommand{\elem}{\smallint\!}

\newcommand{\mmod}[1]{#1\text{-}\ms{Mod}}
\newcommand{\alg}{\text{-}\ms{Alg}}
\newcommand{\spec}{\operatorname{Spec}}
\newcommand{\Set}{\ms{Set}}
\newcommand{\Top}{\mf{Top}}
\newcommand{\sh}{\ms{Sh}}

\newcommand{\A}{\mbb A}
\newcommand{\T}{\mbb T}
\newcommand{\N}{\mbb N}
\newcommand{\Nb}{\ms N}
\newcommand{\NA}{\Nb\hspace{-.4ex}\ltimes\hspace{-.4ex}\A}
\newcommand{\PA}{\mbb{PA}}
\newcommand{\NPA}{\Nb\hspace{-.4ex}\ltimes\hspace{-.4ex}\PA}

\newcommand{\subst}{\mb{subst}}
\newcommand{\VT}{V_\T\hspace{-.4ex}\ltimes\hspace{-.4ex}\T}
\renewcommand{\models}{\vDash}
\newcommand{\ct}{\varinjlim}

\newcommand{\fp}{\mathit{f.p.}} %

\newcommand\JCoh{J_{\mr{coh}}}

\newcommand\IntJCan{{\mb J}_{\mr{can}}}

\DeclareSymbolFont{bbold}{U}{bbold}{m}{n}
\DeclareSymbolFontAlphabet{\bbm}{bbold}

\DeclareFontFamily{U}{dmjhira}{}
\DeclareFontShape{U}{dmjhira}{m}{n}{ <-> dmjhira }{}
\DeclareRobustCommand{\yon}{\text{\usefont{U}{dmjhira}{m}{n}\symbol{"48}}}

\NewDocumentCommand\AxiomDCA{}{DCA}
\NewDocumentCommand\PrintAxiomDCA{}{
  \begin{axiom}[\AxiomDCA]
    The evaluation functor $\ass- \colon \mc C[\NA] \to \mc S$ is \emph{fully faithful}.
  \end{axiom}
}

\NewDocumentCommand\AxiomLC{}{LC}
\NewDocumentCommand\PrintAxiomLC{}{
  \begin{axiom}[\AxiomLC]
    For any $\varphi\in\mc C[\NA]$, let $\ms{PU}(\varphi)$ denote the set of partitions of unity, whose elements are finitely indexed families of formulas $\set{\psi_i \hook\varphi}_{i\in m}$ such that $\varphi = \bigvee_{i\in m}\psi_i$. Then for any family of sets $P \colon \ass{\varphi} \to \mc S$, if $P$ is inhabited in each fibre, then there exists $\set{\psi_i}_{i\in m}\in\ms{PU}(\varphi)$, such that $P$ has sections over each subset $\ass{\psi_i}$.
  \end{axiom}
}

\title{A definability principle for coherent theories and computability structures in arithmetic}

\titlerunning{A definability principle for coherent theories}

\author{Jonathan Sterling}{Computer Laboratory, University of Cambridge, United Kingdom \and \url{https://www.jonmsterling.com/index/} }{js2878@cl.cam.ac.uk}{https://orcid.org/0000-0002-0585-5564}{This work was funded in part by the United States Air Force Office of Scientific Research under grant FA9550-23-1-0728 (\emph{New Spaces for Denotational Semantics}; Dr Tristan Nguyen, Program Manager). Views and opinions expressed are however those of the authors only and do not necessarily reflect those of AFOSR.}

\author{Lingyuan Ye}{Computer Laboratory, University of Cambridge, United Kingdom \and \url{https://yelingyuan.fr} }{ly386@cam.ac.uk}{https://orcid.org/0000-0002-8983-0099}{}

\authorrunning{J. Sterling and L. Ye} 

\Copyright{Jonathan Sterling and Lingyuan Ye} 



\nolinenumbers %

\begin{document}

\maketitle

\begin{abstract}
  We prove a synthetic definability principle that holds in the internal logic of the classifying topos of any coherent theory, generalising the related duality axioms for Horn theories that have seen recent use in synthetic mathematics. In the case of the classifying topos of a coherent theory of arithmetic, the definability principle substantiates a new analogy between synthetic computability and arithmetic. In particular, we show that its generic model $\Nb$ in its classifying topos satisfies \emph{Church's thesis}; we also have a dominance $\Sigma$ of \emph{definable propositions}, equivalently \emph{$\Nb$-semi-decidable} propositions, which satisfies the \emph{enumerability axiom} $\Nb \surj \Sigma^{\Nb}$ from synthetic computability. This makes $\Sigma$ a Lawvere fixed-point object, corresponding to G\"odel's fixed-point construction. We also prove the second incompleteness theorem for coherent arithmetic via the definability principle, by constructing the internal provability predicate $\bx \colon \Sigma \to \Sigma$ and showing it has \emph{strong L\"ob induction}.
\end{abstract}

\section{Introduction}\label{sec:intro}

\paragraph*{A synthetic definability principle}

In recent years, there have been many developments of synthetic mathematics, including synthetic algebraic geometry~\cite{Cherubini_Coquand_Hutzler_2024}, synthetic domain theory~\cite{sterling2025domains}, synthetic topology~\cite{cherubini2024foundation}, synthetic higher category theory~\cite{gratzer_et_al:LIPIcs.LICS.2026.52}, \emph{etc.}, that are all based on a certain \emph{duality principle} valid internally in the classifying topoi of Horn theories.

In the classifying topos $\Set[\T]$ of a Horn theory $\T$, let $V_\T$ be the generic $\T$-model. For any $V_\T$-algebra $A$, \emph{viz.}\ an internal $\T$-model equipped with a homomorphism $V_\T \to A$, we can define internally its \emph{spectrum} as 
\[ \spec A \coloneq V_\T\alg(A,V_\T), \]
where $V_\T\alg$ is treated as the internal category of $V_\T$-algebras in $\Set[\T]$. The spectrum construction is part of an internal adjunction, where we write $\mc S$ for the internal category of sets in $\Set[\T]$ (\emph{cf.}\ Sterling and Ye~\cite[Prop.~2.3]{sterling2025domains}),
\[\begin{tikzcd}
	{V_\T\alg\op} & {\mc S}
	\arrow[""{name=0, anchor=center, inner sep=0}, "\spec"', curve={height=16pt}, from=1-1, to=1-2]
	\arrow[""{name=1, anchor=center, inner sep=0}, "{\mc O}"', curve={height=16pt}, from=1-2, to=1-1]
	\arrow["\dashv"{anchor=center, rotate=-90}, draw=none, from=1, to=0]
\end{tikzcd}\]
The left adjoint takes any set $X$ internal to $\Set[\T]$ to the product algebra $\prod_{x\in X}V_\T \cong V_\T^X$. Following the terminology of \emph{ibid.}, we call a $V_\T$-algebra \emph{spatial}, or an internal set $X$ \emph{sober}, if they are \emph{fixed-points} of this adjunction. Concretely, a $V_\T$-algebra $A$ is spatial if the canonical evaluation map $A \to V_\T^{\spec A}$ is an isomorphism of $V_\T$-algebras, and similarly for sober sets.

It was first observed by Kock~\cite{kock2014dualitygenericalgebras} that non-trivial spatial algebras and sober sets exist; \emph{e.g.}\ all representables in $\Set[\T]$ are sober. This was later studied in the context of algebraic geometry by Blechschmidt~\cite{blechschmidt:2017}, and shown in the unpublished note~\cite{blechschmidt_general_2020} that all internally finitely presented $V_\T$-algebras are spatial. This duality principle is termed ``synthetic quasi-coherence'' in~\cite{blechschmidt:2017} through its connection with quasi-coherent sheaves on schemes.

However, a special case of this principle was already noticed by Blass~\cite{blass_functions_1986} in 1986. Consider the free $V_\T$-algebra generated by one generator $V_\T[\ms x]$. Blass directly showed that  
\[ V_\T[\ms x] \cong V_\T^{V_\T}. \]
It is not hard to see this is a consequence of the duality principle, since by construction $\spec V_\T[\ms x] \cong V_\T$. However, Blass interpreted this as a \emph{definability} result: in $\Set[\T]$, functions between the generic model $V_\T$ are all definable by terms in $\T$ with parameters from $V_\T$.

This will be our working intuition when we generalise the duality principle for Horn theories to a \emph{definability principle} for an arbitrary coherent theory $\T$. Internally in the classifying topos $\Set[\T]$, we can construct the coherent theory $\VT$ of ``$V_\T$-algebras'' (\cref{def:theoryofdiagram}). This has an internal syntactic pretopos $\mc C[\VT]$. The definability principle for the coherent theory $\T$ then states that the canonical evaluation internal functor
\[ \ass- \colon \mc C[\VT] \to \mc S, \]
obtained by the fact that $V_\T$ is itself a $V_\T$-algebra, is \emph{fully faithful} (\cref{thm:sqcforcoherent}). In fact, we will see that externally it is nothing but the \emph{Yoneda embedding for fibred categories}.

Notice that $\mc C[\VT]$ is constructed by \emph{syntactic data} (up to pretopos completion): it has objects as \emph{formulas in contexts} in $\VT$ and morphisms as \emph{provably functional formulas} up to provability in $\VT$. Hence, the fully faithfulness of the interpretation functor $\ass-$ exactly says that, functions between sets lying in the image of $\ass-$ are \emph{definable} in $\VT$. 

We will see that this definability principle for coherent theories is a proper generalisation of the duality principle for Horn theories (\cref{thm:qccohgeneraliseqchorn}). The latter already provides a unifying way of explaining many peculiar \emph{non-geometric} properties satisfied by the generic model. For instance, it has long been observed by Kock~\cite[Prop.~2.2]{kock1976universal} that the generic ring is a field, and this is a consequence of synthetic quasi-coherence (\emph{cf}.~\cite[Sec.~6.2]{blechschmidt_general_2020}). However, we will see in \cref{exm:generic-proposition} that, the $\dneg$-denseness of the generic proposition in the Sierpi\'nski topos $\mc I$ is a consequence of the definability principe for the coherent theory of a proposition, but \emph{not} a consequence of the duality principle for the corresponding algebraic theory.

\paragraph*{Arithmetic and computability}

The second part of this paper concerns a concrete application of the definability principle for a coherent theory of \emph{arithmetic}. It is widely understood from a heuristic perspective that many developments in foundation of mathematics have a close connection with computability theory. For instance, on the side of arithmetic, G\"odel's fixed-point theorem allows one to find fixed-points of formulas; on the side of computability, Kleene's fixed-point theorem allows one to find fixed-points of computable functions. As another example, recursively enumerable subsets exactly corresponds to those subsets that are \emph{definable} by $\Sigma_1$-formulas in arithmetic; this fact, together with Tarski's theorem of undefinability of truth (\emph{cf.}\ \cref{rem:tarski-truth}), directly implies G\"odel's first incompleteness theorem for Peano arithmetic.

We will realise this connection in a mathematically more precise way by looking at the internal language of the classifying topos $\Set[\A]$ for the coherent theory $\A$ of arithmetic introduced by Ye~\cite{ye-categorical-2026}. We will see that as a consequence of the definability principle for $\A$, the generic model $\Nb$ in $\Set[\A]$ satisfies \emph{Church's thesis} (\cref{thm:church}). We are also able to construct a subuniverse $\Sigma \subseteq \Omega$ of \emph{definable propositions} (\cref{def:dominanceofdefinableprop}), which consists exactly of \emph{$\Nb$-semi-decidable} propositions (\cref{prop:definablearesemi-decidale}), and show it forms a \emph{dominance} in the sense of Rosolini~\cite{rosolini1986continuity}. As another consequence of the definability principle for $\A$, this dominance has the \emph{enumerability property}, \emph{i.e.}\ there exists a surjection $\Nb \surj \Sigma^\Nb$ (\cref{thm:sigmalawverefixedpoint}), which implies it is a Lawvere fixed-point object. In fact, to our best knowledge, this is the first non-trivial example of a Lawvere fixed-point object in a \emph{sheaf} topos (\emph{cf.}\ Bauer~\cite{bauer2026laugh}). 

The existence of these structures exhibits a strong analogy between the structure of arithmetic and that of computability, since they form an important part of the axiomatisation of \emph{synthetic computability} as specified by Bauer~\cite{bauer_first_2006}. Intuitively, this means that a large part of the underlying mathematical structures remain the same if we replace the intuitive notion of \emph{computability} by \emph{definability} in arithmetic. We believe this is a concrete realisation of the deep structural connection between arithmetic and computability.

In addition to these common structures, we will also see various constructions that are specific to arithmetic. In particular, the formalisation of provability induces a \emph{modality} $\bx \colon \Sigma \to \Sigma$ on the dominance itself, which satisfies \emph{strong L\"ob induction} (\cref{thm:lob}). As a consequence, this establishes the \emph{second incompleteness theorem} for $\A$ completely in the internal language of $\Set[\A]$ as a consequence of the definability principle (\cref{cor:secondincomp}). We will also see that this implies certain differences between arithmetic and computability, where Post's theorem and Phoa's principle for $\Sigma$ do \emph{not} hold in $\Set[\A]$ (\cref{prop:failureofpost,prop:failofphoa}). 

\section{The definability principle for coherent theories}\label{sec:qcforcoh}

In this section we will formulate and prove the definability principle for coherent theories. We work with a constructive meta-theory, and write the base universe as $\Set$. 

\paragraph*{The diagram theory of a model}

As mentioned in \cref{sec:intro}, what will play an important role is the theory of ``$V_\T$-algebras'' for the generic model $V_\T$ of a coherent theory $\T$. In model theory, this is better-known as the \emph{diagram theory} of a model (\emph{cf.}\ Marker~\cite[Def.~2.3.2]{marker2002model}):

\begin{definition}[Diagram theory of a model]\label{def:theoryofdiagram}
  Let $\T$ be any coherent theory and let $M$ be a $\T$-model. Then the coherent theory of \emph{diagram of $M$}, denoted as $M\!\ltimes\!\T$, is defined as follows:
  \begin{itemize}
    \item it extends the language of $\T$ with constants $c_m$ of sort $s$ for any element $m\in M_s$;\footnote{As it causes no ambiguity, we will often write $m$ for the formal constant $c_m$.}
    \item it extends the axioms of $\T$ with all coherent sentences that are true in $M$.
  \end{itemize}
\end{definition}

Here by a coherent \emph{sentence} we mean a closed formula, \emph{viz.}\ one with no free variable. By construction, the diagram theory of $M$ classifies $\T$-homomorphisms out of $M$:

\begin{proposition}\label{prop:diagrammodel}
  For any $\T$-model $M$, there is a natural equivalence 
  \[ \mmod{M\! \ltimes\! \T} \simeq M/\mmod{\T}. \]
\end{proposition}
\begin{proof}
  Directly from construction; see also \emph{e.g.}\ Breiner~\cite[\S2.4]{breiner2014scheme}.
\end{proof}

\begin{remark}[Diagram theory as a filtered colimit]
  For any coherent theory $\T$ and any $\T$-model $M$, Breiner~\cite[\S2.4]{breiner2014scheme} has also shown how to compute the syntactic pretopos $\mc C[M\!\ltimes\!\T]$ for the diagram theory of $M$. By viewing $M$ as a coherent functor $M \colon \mc C[\T] \to \Set$, the pretopos $\mc C[M\!\ltimes\!\T]$ can be computed as the following filtered colimit of categories,
  \[ \mc C[M\!\ltimes\!\T] \simeq \ct_{(\varphi,x)\in\elem M}\mc C[\T]/\varphi, \]
  where $\elem M$ is the category of elements of $M$. Since $M$ is in particular left exact, $\elem M$ will be filtered, and this filtered colimit of categories will automatically be a pretopos.
\end{remark}

\paragraph*{The diagram theory of the generic model and the path topos}

For a coherent theory $\T$, we shall then focus on the \emph{internal coherent theory} $\VT$ of the diagram theory of $V_\T$ internally in its classifying topos $\Set[\T]$. Our first goal is to observe that, the relative classifying topos of $\VT$ over $\Set[\T]$ is equivalent to its \emph{path topos}.

Let $\mc I$ be the Sierpi\'nski topos. It is a presheaf topos $\mc I \simeq [\bbm 2,\Set]$, where $\bbm 2 = \set{0<1}$. In particular, $\mc I$ is \emph{exponentiable} in the 2-category $\Top$ of topoi (\emph{cf.}\ Johnstone~\cite[B4.3.3]{johnstone2002sketches}), and we call the exponential $\Set[\T]^{\mc I}$ the \emph{path topos} of $\Set[\T]$. 

From a categorical perspective, $\mc I$ is equivalent to the tensor $\bbm 2 \otimes \Set$ in $\Top$. In particular, $\mc I$ is naturally equipped with two points linked by a 2-cell. Under exponentiation, this induces two natural geometric morphisms $\partial_0,\partial_1 \colon \Set[\T]^{\mc I} \to \Set[\T]$, with a geometric transformation $\partial_0 \nt \partial_1$. We show that $\partial_0$ is exactly the relative classifying topos for the internal diagram theory $\VT$:

\begin{theorem}\label{thm:diagtheoryispath}
  Let $\Set[\T][\VT] \to \Set[\T]$ be the relative classifying topos of the internal coherent theory $\VT$ over $\Set[\T]$. It is equivalent to $\partial_0 \colon \Set[\T]^{\mc I} \to \Set[\T]$ over $\Set[\T]$,
  \[\begin{tikzcd}[column sep = small]
    {\Set[\T][\VT]} && {\Set[\T]^{\mc I}} \\
    & {\Set[\T]}
    \arrow["\simeq", from=1-1, to=1-3]
    \arrow[from=1-1, to=2-2]
    \arrow["{\partial_0}", from=1-3, to=2-2]
  \end{tikzcd}\]
\end{theorem}
\begin{proof}
  Notice that a topos over $\Set[\T]$ can be identified as topos equipped with a $\T$-model. For any such relative topos $M \colon \mc E \to \Set[\T]$, we also use $M$ to denote the corresponding internal $\T$-model $M^*V_\T$ in $\mc E$. We thus have the following natural equivalences
  \begin{align*}
    &\Top/\Set[\T](\mc E,\Set[\T][\VT]) \\
    &\quad\simeq \mmod{\VT}(\mc E) \\
    &\quad\simeq M/\mmod{\T}(\mc E)
  \end{align*}
  The first equivalence holds by construction, and the second equivalence holds by \cref{prop:diagrammodel} and the fact that $M \cong M^*V_\T$. On the other hand, by the universal property of the path topos $\Set[\T]^{\mc I}$, similarly we have natural equivalences
  \begin{align*}
    &\Top/\Set[\T](\mc E,\Set[\T]^{\mc I}) \\
    &\quad\simeq \scomp{f \colon \mc E \to \Set[\T]^{\mc I}}{\partial_0f = M} \\
    &\quad\simeq \scomp{f \colon \mc E \times \mc I \to \Set[\T]}{f_0 = M} \\
    &\quad\simeq \scomp{f \colon [\bbm 2,\Top(\mc E, \Set[\T])]}{f_0 = M} \\
    &\quad\simeq M/\mmod{\T}(\mc E)
  \end{align*}
  In particular, the second equivalence holds by the universal property of the exponential; the third equivalence holds since taking product with the Sierpi\'nski topos is equivalently taking the tensor with $\bbm 2$ in $\Top$, \emph{viz.}\ $\mc E \times \mc I \simeq \bbm 2 \otimes \mc E$ (\emph{cf.}\ Johnstone~\cite[B3.3]{johnstone2002sketches}); the final equivalence holds by the fact that $\Top(\mc E,\Set[\T]) \simeq \mmod{\T}(\mc E)$. This way, it follows that the representable functor of $\Set[\T][\VT] \to \Set[\T]$ and $\partial_0 \colon \Set[\T]^{\mc I} \to \Set[\T]$ are naturally equivalent. Thus by the 2-dimensional Yoneda lemma, they must be equivalent in the slice $\Top/\Set[\T]$.
\end{proof}

From this result, we can have a more concrete description of the internal pretopos site $\mc C[\VT]$ as an external fibration over $\mc C[\T]$. Recall that geometric morphisms can be presented by \emph{fibration of sites}, or simply \emph{fibred site}, in the sense of Johnstone~\cite[C2.5.6]{johnstone2002sketches}. A fibred site over $\mc C[\T]$ is simply a cover-reflecting fibration
\[ F \colon (\mc D,K) \to (\mc C[\T],\JCoh), \]
which has a fully faithful right adjoint, so that in particular each fibre $F^\varphi$ over $\varphi\in\mc C[\T]$ has a terminal object. In this case, $F$ is a co-morphism of sites and its right adjoint is a morphism of sites; a fibred site then presents a geometric morphism 
\[ f \colon \sh(\mc D,K) \to \sh(\mc C[\T]), \]
which is induced by right adjoint of $F$ as a site morphism, or equivalently by $F$ as a site comorphism (\emph{cf.}\ Johnstone~\cite[C2.5.1]{johnstone2002sketches}).

\begin{corollary}\label{cor:external-of-internal-site}
  Externally, the internal pretopos site $\mc C[\VT]$ corresponds to the fibred site on the fundamental fibration over $\mc C[\T]$,
  \[ \cod \colon (\mc C[\T]^{\bbm 2},\JCoh) \to (\mc C[\T],\JCoh) \]
\end{corollary}
\begin{proof}
  By Moerdijk and Vermeulen~\cite[Lem.~V.1.1]{moerdijk2000proper}, the path topos $\Set[\T]^{\mc I}$ is indeed presented by the arrow category $\mc C[\T]^{\bbm 2}$ with the coherent topology,
  \[ \Set[\T]^{\mc I} \simeq \sh(\mc C[\T]^{\bbm 2,},\JCoh). \]
  Furthermore, the computation in \emph{loc.\ cit.} implies that $\partial_0 \colon \Set[\T]^{\mc I} \to \Set[\T]$ is presented by $\cod \colon \mc C[\T]^{\bbm 2} \to \mc C[\T]$ as a comorphism of sites.
\end{proof}

\paragraph*{The definability principle}

Under the equivalence given in \cref{thm:diagtheoryispath}, we can now give a short and geometric proof of the definability principle for coherent theories. By \cref{prop:diagrammodel}, $\VT$ classifies $\T$-models equipped with a homomorphism from $V_\T$. The identity $\id \colon V_\T \to V_\T$ is then a model of $\VT$, and hence produces an internal coherent interpretation functor,
\[ \ass- \colon \mc C[\VT] \to \mc S. \]
We show that $\ass-$ is \emph{fully faithful}, by showing that externally it corresponds to the \emph{fibrewise Yoneda embedding} of $\mc C[\T]$. We have already seen in \cref{cor:external-of-internal-site} that $\mc C[\VT]$ externally is the fundamental fibration over $\mc C[\T]$, 
\[ \cod \colon (\mc C[\T]^{\bbm 2},\JCoh) \to (\mc C[\T],\JCoh), \]
whose fibre over $\varphi\in\mc C[\T]$ is the slice $\mc C[\T]/\varphi$. On the other hand, the (large) internal topos $\mc S$ equipped with its canonical topology corresponds externally to the fundamental fibration of $\Set[\T]$, which restricts along $\yon\colon \mc C[\T]\to \Set[\T]$ to the (small-generated) fibred site
\[ (\mc C[\T] \ltimes \mc S, \JCoh \ltimes \IntJCan) \to (\mc C[\T],\JCoh) \]
whose fibre over $\phi\in\mc C[\T]$ is the slice $\Set[\T]/\yon_\phi$. This way, we have the following external description of the internal evaluation functor:

\begin{theorem}[The definability principle for coherent theories]\label{thm:sqcforcoherent}
  The interpretation functor $\ass- \colon \mc C[\VT] \to \mc S$ externally corresponds to the fibrewise Yoneda embedding 
  \[ \mc C[\T] \ltimes \yon \colon \mc C[\T]^{\bbm 2} \hook \mc C[\T] \ltimes \mc S, \]
  which on the fibre over $\varphi\in\mc C[\T]$ is given by 
  \[ (\mc C[\T]\ltimes\yon)^\varphi = \yon \colon \mc C[\T]/\varphi \hook \sh(\mc C[\T]/\varphi) \simeq \sh(\mc C[\T])/\yon_\varphi. \]
  In particular, $\ass-$ is \emph{fully faithful}.
\end{theorem}
\begin{proof}
  The $\VT$-model $\id \colon V_\T \to V_\T$ in $\Set[\T]$ induces a \emph{section} of $\Set[\T][\VT] \to \Set[\T]$. Under the equivalence with the path topos, this corresponds to the geometric morphism for the \emph{constant path},
  \[ \delta \colon \Set[\T] \to \Set[\T]^{\mc I}. \]
  As a relative geometric morphism over $\Set[\T]$, this is induced by a \emph{morphism of fibred sites} (\emph{cf.}\ Bartoli and Caramello~\cite{bartoli2023morphisms}), which by construction is given by the evaluation functor now displayed externally:
  \[ 
    \begin{tikzcd}
      \mc C[\T]^{\bbm 2} 
        \ar[rr,"\ass-"]
        \ar[dr]
      &&
      \mc C[\T]\ltimes \mc S
        \ar[dl]
      \\ 
      &
      \mc C[\T]
    \end{tikzcd}
  \] 

  We claim that $\ass-$ above coincides with the fibrewise Yoneda embedding $\mc C[\T] \ltimes \yon$. Indeed, $\mc C[\T] \ltimes \yon$ is a morphism of sites as well as a morphism of fibrations, since by construction it preserves finite limits and covers. The induced relative geometric morphism is given by the right-down composite in the following diagram,
  \[\begin{tikzcd}[row sep=large]
    {\Set[\T]^{\mc I} \simeq \sh(\mc C[\T]^{\bbm 2})} && {\sh(\mc C[\T] \ltimes \mc S)} \\
    & {\Set[\T] \simeq \sh(\mc C[\T])}
    \arrow["{\sh(\mc C[\T] \ltimes \yon)}", from=1-1, to=1-3]
    \arrow["{\delta^*}"', from=1-1, to=2-2]
    \arrow["\simeq", from=1-3, to=2-2]
  \end{tikzcd}\]
  By traversing the various constructions, the composite $\sh(\mc C[\T]^{\bbm 2}) \to \sh(\mc C[\T] \ltimes \mc S) \simeq \sh(\mc C[\T])$ takes an arrow $\varphi \to \psi$ in $\mc C[\T]^{\bbm 2}$ to $\varphi\in\mc C[\T]$. On the other hand, $\delta$ is also induced by the morphism of sites $\dom \colon \mc C[\T]^{\bbm 2} \to \mc C[\T]$. This shows the above diagram commutes, and thus $\ass-$ coincides with the fibrewise Yoneda embedding $\mc C[\T] \ltimes \yon$, as they are both restrictions of the inverse image $\delta^*$ along the Yoneda embedding.
\end{proof}

\paragraph*{Relation with the duality principle for Horn theories}

In the final part of this section, we show how the definability principle for coherent theories properly generalises the duality principle for Horn theories established by Blechschmidt~\cite{blechschmidt_general_2020}. Let now $\T$ be a Horn theory. By definition, it is automatically a coherent theory as well. Its classifying topos is the presheaf topos $\Set[\T] \simeq [\mmod{\T}_\fp,\Set]$, where $\mmod{\T}_\fp$ is the category of finitely presented $\T$-algebras. As $\mmod{\T}_\fp$ has finite colimits, $\Set[\T$] is indeed a coherent topos (\emph{cf.}\ Johnstone~\cite[D3.3.1]{johnstone2002sketches}). 

As a site, $\mmod{\T}_\fp\op$ fully faithfully embeds into the pretopos site of $\T$:

\begin{lemma}\label{lem:freepretoposfullyfaithful}
  There is a canonical fully faithful embedding $\mmod{\T}_\fp\op \hook \mc C[\T]$.
\end{lemma}
\begin{proof}
  Notice that $\mc C[\T]$ is the full subcategory of coherent objects in $\Set[\T]$ (\emph{cf.}\ Johnstone~\cite[D3.3.8]{johnstone2002sketches}). As objects in $\mmod{\T}_\fp\op$ are representable in $\Set[\T] \simeq [\mmod{\T}_\fp,\Set]$, they are coherent. Thus, $\mmod{\T}_\fp\op$ as a full subcategory of $\Set[\T]$ is contained in $\mc C[\T]$.
\end{proof}

\begin{remark}[The free pretopos construction from a syntactic perspective]\label{rem:freepretopossyntactic}
  The inclusion $\mmod{\T}_\fp\op \hook \mc C[\T]$ computes the \emph{free pretopos} generated from the lex category $\mmod{\T}_\fp\op$. From a logical perspective, $\mmod{\T}_\fp\op$ can be viewed as the \emph{cartesian syntactic category} of the Horn theory $\T$ (\emph{cf.}\ Johnstone~\cite[D3.1]{johnstone2002sketches}). Its objects can be equivalently viewed as \emph{finite conjunctions of equations in contexts} in $\T$. For any such formula $\varphi(\ov{\ms x})$, it corresponds to the finitely presented $\T$-algebra $T\gr{\ms{\ov x}}{\varphi(\ov{\ms x})}$, where the variables in the context are generators and $\varphi$ specifies the generating congruence. The fact that it fully faithfully embeds into $\mc C[\T]$ is a conservativity result between cartesian logic and coherent logic, \emph{i.e.}\ if $\T$ is a Horn theory, then any $\T$-provably functional coherent formula is already defined by a term of $\T$.
\end{remark}

Since \cref{lem:freepretoposfullyfaithful} is proven constructively, we can apply it internally in any topos. This gives us the following comparison for a Horn theory $\T$:

\begin{theorem}\label{thm:qccohgeneraliseqchorn}
  The definability principle for $\T$ as a coherent theory implies the duality principle for $\T$ as a Horn theory, \emph{i.e.}\ for any finitely presented $V_\T$-algebra $A$, the canonical evaluation map $A \to V_\T^{\spec A}$ is an isomorphism.
\end{theorem}
\begin{proof}
  Internally in $\Set[\T]$, the diagram theory $\VT$ by construction is exactly the theory of $V_\T$-algebras. Observe that internally we thus have the following diagram,
  \[
  \begin{tikzcd}
    V_\T\alg_\fp\op \ar[dr, "\spec"'] \ar[r, hook] & \mc C[\VT] \ar[d, hook, "\ass-"] \\
    & \mc S
  \end{tikzcd}
  \]
  The top horizontal arrow is fully faithful by \cref{lem:freepretoposfullyfaithful}, and the right vertical map being fully faithful is the statement of the definability principle for the coherent theory $\T$. This implies that $\spec$ is fully faithful, if we show the above diagram commutes. For any finitely presented $V_\T$-algebra $A = T\gr{\ov{\ms x}}{\varphi(\ov{\ms x})}$, by \cref{rem:freepretopossyntactic} its image in $\mc C[\VT]$ is indeed the formula in context $\varphi(\ov{\ms x})$. This way, we have the following isomorphisms,
  \[ \spec A \cong V_\T\alg(T\gr{\ms{\ov x}}{\varphi(\ov{\ms x})},V_\T) \cong \scomp{\ov{\ms x}\in V_\T}{\varphi(\ov{\ms x})} \cong \ass{\varphi(\ov{\ms x})}. \]
  In particular, the second isomorphism holds by the universal property of the finitely presented algebra $T\gr{\ov{\ms x}}{\varphi(\ov{\ms x})}$, and the third isomorphism holds by the definition of the evaluation functor $\ass{-}$, which takes the interpretation of $\varphi(\ov{\ms x})$ in the $\VT$-model of identity on $V_\T$. The duality principle for the Horn theory $\T$ then follows from the fully faithfulness of $\spec$: we have seen in \cref{sec:intro} that $\spec V_\T[\ms x] \cong V_\T$, and thus we have
  \[ V_\T^{\spec A} \cong (\spec V_\T[\ms x])^{\spec A} \cong V_\T\alg(V_\T[\ms x],A) \cong A. \qedhere \]
\end{proof}

\begin{remark}[Duality and definability]
  From the proof of \cref{thm:qccohgeneraliseqchorn}, it is easy to see that the duality perspective, \emph{i.e.}\ the canonical map $A \to V_\T^{\spec A}$ is an isomorphism for $A\in V_\T\alg_\fp$, and the definability perspective, \emph{i.e.}\ the cartesian syntactic category $V_\T\alg_\fp\op$ fully faithfully embeds into $\mc S$, are equivalent. However, it seems necessary to take the definability perspective for coherent theories, essentially because their models do not admit \emph{free constructions}.
\end{remark}

To show that the definability principle for coherent theories is a proper generalisation for the duality principle for Horn theories, we look at the example of Sierpi\'nski topos:\footnote{We thank \emph{Quentin Schroeder} for asking the second author how to prove the $\dneg$-denseness of the generic proposition in $\mc I$ via quasi-coherence, whose analysis has now turned into \cref{exm:generic-proposition}.}

\begin{example}[The $\dneg$-denseness of the generic proposition]\label{exm:generic-proposition}
  The Sierpi\'nski topos $\mc I$ is the classifying topos for \emph{propositions}. The theory of propositions can in fact be presented as an algebraic theory $\mbb P_a$, with a single sort, no function symbols, and a single axiom $\top \vdash_{\ms x,\ms y} \ms x = \ms y$. We denote the generic model as $\mb p$ in $\mc I$. As a subterminal in $\mc I \simeq [\bbm 2,\Set]$, $\mb p$ corresponds to the arrow $\emptyset \to 1$. It is then easy to see that $\neg\neg\mb p$ holds in $\mc I$.

  However, the duality principle for $\mbb P_a$ \emph{cannot} imply $\neg\neg\mb p$. By Blechschmidt~\cite[Thm.~4.11]{blechschmidt_general_2020}, the duality principle not only holds in its classifying topos $\mc I$, but also in all of its subtopoi containing the generic model $\mb p$. The \emph{closed} subtopos determined by $\mb p$ contains itself; it becomes the initial object $0$ there, and hence is not $\neg\neg$-dense. This shows that $\neg\neg\mb p$ cannot be the consequence of the duality principle for the algebraic theory $\mbb P_a$.

  On the other hand, $\mc I$ is also a coherent topos, and a presentation of the coherent theory $\mbb P$ it classifies simply has a single propositional constant $\ms p$ with no additional axioms. By the definability principle for $\mbb P$, $\neg\mb p = (\mb p \to 0)$ is isomorphic to $\mc C[\mb p\!\ltimes\!\mbb P](\ms p,\bot)$; in other words, $\neg\mb p$ is equivalent to $\mb p\!\ltimes\!\mbb P \vdash(\ms p \vdash \bot)$ in $\mc I$. The latter is absurd, since $1$ by construction is a model of $\mb p\!\ltimes\!\mbb P$. This way, it follows that $\neg\neg\mb p$ holds.

  From a definability perspective, the fact that the duality principle for $\mbb P_a$ fails to establish the $\dneg$-denseness of $\mb p$ is because the initial object $0$ does \emph{not} belong to the cartesian syntactic category of $\mb p\!\ltimes\!\mbb P_a$; however, $0$ does belong to the \emph{coherent} syntactic category of $\mb p\!\ltimes\!\mbb P$. Hence, by \cref{thm:sqcforcoherent} we can compute the exponential $\neg\mb p$ in the latter case.
\end{example}

\section{Coherent arithmetic}\label{sec:coh-arith}

After the general development of the definability principle for coherent theories, we will now focus on its application in arithmetic as explained in \cref{sec:intro}. Our goal in this section is to introduced a coherent theory $\A$ of arithmetic following Ye~\cite{ye-categorical-2026}. However, instead of recalling the detailed constructions in \emph{loc.\ cit.}, here we use a simpler but equivalent description of $\A$ as the coherent fragment of $I\Sigma_1$. We first introduce various subclass of arithmetic formulas:

\begin{definition}[$\Delta_0$- and $\Sigma_1$-formulas]\label{def:sigma-one-formula}
  Let $(\mb 0,\ms s,+,\cdot,<)$ be the usual language of arithmetic. By a \emph{bounded} existential quantifier or universal quantifier we mean one of the form 
  \[ \exists\ms x.\,\ms x < t \wedge \varphi, \quad \forall\ms x.\,\ms x < t \to \varphi, \]
  where $t$ is a term that does not contain the free variable $\ms x$. We write the bounded quantifiers as $\beq{\ms x}t\varphi$ and $\buq{\ms x}t\varphi$. An arithmetic formula is $\Delta_0$, if it only involves the positive connectives $\top,\wedge,\bot,\vee$ and bounded quantifiers. An arithmetic formula is $\Sigma_1$ if additionally (unbounded) existential quantifiers are allowed.
\end{definition}

\begin{remark}[$\Delta_0$-formulas are complemented]
  Though we do not allow negation in the definition of $\Delta_0$-formulas, they are indeed \emph{complemented} by $\Delta_0$-formulas in the coherent arithmetic we are about to define (\emph{cf.}\ Ye~\cite[\S 3.4]{ye-categorical-2026}). Hence, there is no lose of generality here with the usual definition of $\Delta_0$-formulas, which allow negation.
\end{remark}

\begin{definition}[Coherent arithmetic]\label{def:cohrentarith}
  The classical arithmetic theory $I\Sigma_1$ has the Peano axioms, but with induction restricted to $\Sigma_1$-formulas (\emph{cf.}\ Hájek and Pudlák~\cite[\S I.1.(c)]{Hájek_Pudlák_2017}). The coherent arithmetic $\A$ is the $\Sigma_1$-fragment of $I\Sigma_1$: its formulas are $\Sigma_1$-formulas; a sequent $\varphi \vdash_{\ovs x} \psi$ is provable in $\A$ if and only if the sentence $\forall\ovs x.\, \varphi \to \psi$ is provable in $I\Sigma_1$.
\end{definition}

\begin{remark}[The justification of $\A$ as a coherent theory]\label{rem:coh-ari-is-coh}
  From \cref{def:cohrentarith}, $\A$ fails to be a coherent \emph{a priori}, since it contains (bounded) universal quantifiers, which are usually not preserved by coherent functors. However, this is justified by the following semantic fact: the syntactic category $\mc C[\A]$ is a coherent category with a parametrised natural numbers object (PNNO); furthermore, any coherent functor that preserves PNNO also preserves bounded universal quantifiers. For more information we refer the reader to Ye~\cite{ye-categorical-2026}.
\end{remark}

\begin{remark}[A normal form theorem for formulas in coherent arithmetic]\label{rem:normalformincoharith}
  In fact, Prop.~3 of Ye~\cite{ye-categorical-2026} establishes a normal form theorem in $\A$: every formula $\varphi(\ov{\ms x})$ is equivalent to one of the form $\exists\ms y.\,\psi(\ov{\ms x},\ms y)$, where $\psi(\ov{\ms x},\ms y)$ is $\Delta_0$. 
\end{remark}

\begin{remark}[A universal characterisation of $\A$]\label{rem:universal-A}
  \cref{def:cohrentarith} is purely syntactic. However, one of the main results of Ye~\cite{ye-categorical-2026} is that $\A$ can also be characterised by a \emph{universal property}: the syntactic category $\mc C[\A]$ is the \emph{initial} coherent category with a {PNNO}. Hence, we may also equivalently define $\A$ through this universal property, though having a concrete syntactic presentation will be useful later. In fact, similar characterisations would also be valid for the theory of Peano arithmetic $\mbb{PA}$ (resp.\ Heyting arithmetic $\mbb{HA}$), whose syntactic category presents the initial Boolean (resp.\ Heyting) category with a {PNNO}.
\end{remark}

\begin{remark}[Relation to arithmetic universes]\label{rem:arith-universe}
  In fact, it is not hard to see from Ye~\cite{ye-categorical-2026} that the initial coherent category with PNNO, presented as $\mc C[\A]$, also has parametrised list objects. This suggests that the initial \emph{arithmetic universe} introduced by Joyal, and defined as those pretopoi having parametrised list objects by Maietti~\cite{maietti_joyals_2010}, should simply be the exact-completion of $\mc C[\A]$.
\end{remark}

\section{The axiomatisation of the classifying topos of coherent arithmetic}\label{sec:axioms}

Let $\Set[\A] \simeq \sh(\mc C[\A],\JCoh)$ be the classifying topos of the coherent arithmetic $\A$. Internally in $\Set[\A]$, there is a generic $\A$-model $\Nb$, which is the representable object $\yon_{\top(\ms x)}$ on the trivial formula $\top(\ms x)$ within the context of a single free variable in $\mc C[\A]$. The goal of this section is to describe our axiomatisation of the internal language of the topos $\Set[\A]$.

However, before that, since the generic model $\Nb$ in many aspects behaves as a natural numbers object, let us emphasis the difference between $\Nb$ and the actual natural numbers object $\N$ in $\Set[\A]$. As $\Set[\A]$ is a sheaf topos, the latter is an infinite coproduct $\N \cong \coprod_{n\in\omega}1$ in $\Set[\A]$. By taking closed terms
\[ \mb n \coloneq \underbrace{\mb s \cdots \mb s}_{n \text{ times}}(\mb 0) \]
for each $n\in\omega$, we indeed have an embedding $\N \hook \Nb$; the fact that this is an embedding is due to the fact that $\mb n \neq \mb m$, \emph{viz.}\ the sequent $\mb n = \mb m \vdash \bot$, is provable in $\A$ for $n\neq m$. 

\begin{proposition}\label{prop:genericNbisnotN}
  The embedding $\N \hook \Nb$ is not an isomorphism in $\Set[\A]$.
\end{proposition}
\begin{proof}
  Note that $\Nb$ is represented in by $\top(\ms x)\in C[\A]$, so we know that
  \[ \Set[\A](\Nb,\Nb) \cong \mc C[\A](\top(\ms x),\top(\ms x)), \]
  where by construction morphisms in $\mc C[\A]$ are provably functional formulas in $\A$ up to provable equivalence, and thus are externally \emph{enumerable} by $\omega$. On the other hand, since $\N \cong \coprod_{n\in\omega}1$ is an infinite coproduct in $\Set[\A]$, we have 
  \[ \Set[\A](\N,\N) \cong \prod_{n\in\omega}\Gamma\N. \]
  Since there is evidently an embedding $\omega \hook \Gamma\N$, there is an embedding from the function space $\omega^\omega$ into the set of endomorphisms of $\N$ in $\Set[\A]$,
  \[ \omega^\omega \cong \prod_{n\in\omega}\omega \hook \prod_{n\in\omega}\Gamma\N \cong \Set[\A](\N,\N). \]
  Now by the Cantor diagonal argument, there cannot be an isomorphism from an enumerable set to a set containing $\omega^\omega$. Thus $\Nb$ and $\N$ cannot be isomorphic in $\Set[\A]$. 
\end{proof}

\begin{remark}[Formal and concrete numbers]
  By \cref{prop:genericNbisnotN}, internally in $\Set[\A]$ one can see clearly the difference between the existential quantification in the theory $\A$, which will correspond to quantifying over elements in $\Nb$ via the interpretation functor $\ass-$, and quantification over the natural numbers object $\N$. We will come back to this when we discuss formal provability (\emph{cf.}\ \cref{rem:provabilityandformalprovability}).
\end{remark}

As mentioned in \cref{sec:intro}, the most important axiom is the definability principle for the coherent theory $\A$. Let $\NA$ denote the internal diagram theory over $\Nb$ as in \cref{def:theoryofdiagram}. Let us write $\mc C[\NA]$ as the syntactic category of the internal coherent theory $\NA$. As before, we also write $\mc S$ for the internal category of sets in $\Set[\A]$. The corresponding \emph{definability principle for coherent arithmetic (DCA)} can then be stated as follows:

\PrintAxiomDCA

We say a set in $\mc S$ is \emph{definable} when it lies in the essential image of the embedding $\ass-$; the axiom \AxiomDCA{} then implies that all functions between definable sets are in fact definable by formulas in $\NA$. Note that under \cref{def:theoryofdiagram}, a formula $\varphi(\ov{\ms x})$ in $\NA$ is simply a formula in $\A$ with possibly constants from $\Nb$. This way, $\ass{\varphi(\ov{\ms x})}$ by construction is given by
\[ \ass{\varphi(\ov{\ms x})} = \scomp{\ov{x}\in\Nb}{\Nb \models \varphi(\ov x)}. \]

\begin{example}[Finite sets are definable]\label{exa:finitesetsdefinable}
  We mention here that finite sets in $\mc S$ are definable. For any $n\in\N$, consider the following coherent formula $\varphi_n(\ms x)$,
  \[ \varphi_n(\ms x) \coloneq \bigvee_{i\in n} \ms x = \mb i, \]
  where recall that $\mb i$ denotes the closed term corresponding to the natural number $i$ in $\Nb$. The interpretation of $\varphi_n$ is exactly the finite set $n = \set{0,1,\cdots,n-1}$.
\end{example}

The only other axiom we are going to impose is a form of \emph{local choice}:

\PrintAxiomLC

\begin{remark}[The justification of local choice]
  The fact that \AxiomLC{} holds in $\Set[\A]$ essentially follows from the fact that the coherent topology on $\mc C[\A]$ is \emph{finitary}. A similar justification can be found in Cherubini \emph{et al.}~\cite[\S 8.7]{Cherubini_Coquand_Hutzler_2024}.
\end{remark}

What's surprising is that in this case, local choice of $\Nb$ indeed implies that $\Nb$ is \emph{projective}. For this we first observe that any definable cover of $\Nb$ can be refined to a disjoint cover:

\begin{proposition}\label{prop:refinecover}
  Every finite definable cover $\Nb = \bigcup_{i\in n}X_i$ can be refined to a \emph{disjoint} definable cover $\Nb = \bigcup_{i\in n}Y_i$, where $Y_i \subseteq X_i$, and $Y_i \cap Y_j = 0$ for $i \neq j$.
\end{proposition}
\begin{proof}
  By assumption, we have $X_i = \ass{\varphi_i(\ms x)}$ for any $i\in n$. By the normal form theorem for formulas in $\A$ (\emph{cf.}\ \cref{rem:normalformincoharith}), $\varphi_i(\ms x)$ is equivalent to one of the form $\exists\ms y.\,\psi_i(\ms x,\ms y)$, where $\psi_i(\ms x,\ms y)$ is $\Delta_0$; let us also write the complement of $\psi_i$ as $\qsi{\psi_i}$. We may then define $\varphi_i'$ as follows,
  \[ \varphi_i'(\ms x) \coloneq \exists\ms y.\, \psi_i(\ms x,\ms y) \wedge \buq{\ms z}{\mb s\ms y}\bigwedge_{j\neq i}\qsi{\psi_i}(\ms x,\ms z). \]
  By construction, $\varphi_i' \vdash_{\ms x} \varphi_i$, while $\varphi_i' \wedge \varphi_j' \vdash_{\ms x} \bot$ for $i \neq j$, and still we have $\top \vdash_{\ms x} \bigvee_{i\in n} \varphi_i'(\ms x)$. Thus, by taking $Y_i \coloneq \ass{\varphi_i'}$, we obtain a disjoint definable cover of $\Nb$.
\end{proof}

\begin{corollary}\label{cor:Nbisprojective}
  Assuming \AxiomLC, $\Nb$ is projective.
\end{corollary}
\begin{proof}
  This is a direct consequence of \AxiomLC{} and \cref{prop:refinecover}. Given any surjection $R \surj \Nb$, by \AxiomLC{} there is a finite definable cover $\Nb = \bigcup_{i\in n}X_i$ where we can find local sections $s_i \colon X_i \hook R$. By \cref{prop:refinecover}, we can take a refined disjoint cover $\Nb = \coprod_{i\in n}Y_i$, where then the family of functions $\set{(s_i)_{\lvert Y_i}}_{i\in n}$ defines a global section on $\Nb$.
\end{proof}

\begin{remark}[The use of local choice]
  Throughout this paper we are only going to use \AxiomLC{} once, when we show the subuniverse of definable propositions $\Sigma$ (\cref{def:dominanceofdefinableprop}) forms a \emph{dominance} (\emph{cf.}\ \cref{sec:dominanceofdefinable}). Hence, if the reader does not insist on $\Sigma$ forming a dominance, then we can work with the single definability axiom (\AxiomDCA) alone.
\end{remark}

\section{Definability, coding, and the Church's thesis}

From this point on, we will mainly work within the internal language of $\Set[\A]$, by utilising the two axioms (\AxiomDCA, \AxiomLC) introduced in \cref{sec:axioms}. Our goal in this section is to show that, under \AxiomDCA, the generic model $\Nb$ satisfies a version of \emph{Church's thesis}. 

To motivate our development, observe that the generic model $\Nb$ is definable, as $\Nb \cong \ass{\top(\ms x)}$. Hence, we may expect that parts of the proof of \cref{prop:genericNbisnotN} can be worked out internally. In particular, by \AxiomDCA{} we have that in $\mc S$,
\[ \Nb^\Nb \cong \mc C[\NA](\top(\ms x),\top(\ms x)). \]
In other words, endo-morphisms on $\Nb$ are all \emph{definable} by provably functional formulas in $\NA$. This observation at least makes it conceivable that $\Nb$ could satisfy the Church's thesis, since formulas in $\NA$ are \emph{syntactic objects}, thus can be \emph{coded} by $\Nb$ itself.

Hence, to prove Church's thesis for $\Nb$, we need to develop some elementary theory of \emph{G\"odel coding} of the arithmetic theory $\NA$. As our presentation of $\A$ as the $\Sigma_1$-fragment of $I\Sigma_1$ in \cref{sec:coh-arith}, it is well-understood that all the relevant theory of coding can be performed in this fragment. Here we here only briefly state the required ingredients we need; for more detailed information, we refer the reader to the classical text~\cite{Hájek_Pudlák_2017}.

\paragraph*{G\"odel coding of formulas}\label{subsec:godelcoding}

We take for granted that there is a well-defined G\"odel coding function that takes any string $e$ in the language of $\NA$ to an element $\gn e$ in $\Nb$. The operations on syntax then also extend to operations on codes. For instance, there will be a binary function $\fland$ on $\Nb$, such that for any strings $e,f$ in the language of $\NA$, we have
\[ \gn{e \wedge f} = \gn e \fland \gn f. \]
Similarly for other logical connectives. 

Another important operation is \emph{substitution}. There exists a definable function $\subst$ on $\Nb$, such that for any strings $e,f,g$,
\[ \subst(\gn e,\gn f,\gn g) = \gn{e[f/g]}, \]
where $e[f/g]$ denotes the string obtained by replacing all appearances of $g$ in $e$ by $f$. In most cases $g$ will be some variable $\ms x$. Of course, when we substitute variables in formulas, we need to explicitly avoid variable capture. We do not modify our construction of $\subst$, but insist that in actual usage we only apply it to the cases with no variable capture. This is always achievable by replacing bounded variables in the formula before we plug it into $\subst$.

For any context $V = \ov{\ms x}$, there is a definable subset $\Phi_V \subseteq \Nb$, enumerating the codes of well-formed formulas in context $V$: for any string $e$ of symbols in the language of $\NA$,
\[ \gn e \in \Phi_V \eff e \text{ is a well-formed formula within the context } V. \]
Furthermore, the set $\Phi_V$ can be defined by a \emph{$\Delta_0$-formula}, which means $\Phi_V$ is a \emph{complemented} subset of $\Nb$ (\emph{cf.}\ \cref{rem:normalformincoharith}).

\paragraph*{The truth predicate}\label{subsec:partialtruth}

One crucial fact about coherent arithmetic is that it is possible to define a \emph{truth predicate} $\tau(\ms x)$: for any $\NA$-sentence $\varphi$, there is a provable equivalence in $\NA$ that
\[ \varphi \dashv\vdash \tau(\gn{\varphi}). \]
In fact, it is also possible to construct a \emph{satisfaction} predicate, that more generally accounts for the satisfaction relation for formulas with free variables. For more details, we refer the reader to Hájek and Pudlák~\cite[Thm.~I.1.75 \& Cor.~I.1.76]{Hájek_Pudlák_2017}.

\begin{remark}\label{rem:truthpredTarski}
  In fact, the truth predicate $\tau$ furthermore satisfies Tarski's truth definitions, in the sense that the following is provable in $\NA$,
  \[ \tau(\ms x \fland \ms y) \dashv\vdash_{\ms x,\ms y} \tau(\ms x) \wedge \tau(\ms y), \]
  and similarly for disjunction $\vee$. The case of existential quantifiers is slightly more involved since it involves evaluating free variables at some constants---this can be achieved by defining a more general \emph{satisfiability predicate}; see Hájek and Pudlák~\cite[\S I.1.(d)]{Hájek_Pudlák_2017} for more details.
\end{remark}

\begin{remark}[Partial truth predicates and Tarski's undefinability of truth]\label{rem:tarski-truth}
  It is a well-known fact by Tarski that if truth is \emph{definable} in a classical system of arithmetic, \emph{i.e.}\ there exists a predicate $\tau(\ms x)$ satisfying $\tau(\gn{\varphi}) \eq \varphi$ for all classical sentences, then the system must be inconsistent. This is due to the fact that, by G\"odel's diagonal argument and the existence of complement, there exists a fixed-point $\theta$ of $\neg\tau(\ms x)$ satisfying $\theta \eq \neg\tau(\gn{\theta})$. By definition we also have $\theta \eq \tau(\gn{\theta})$, thus the system must be inconsistent. However, the existence of the truth predicate for the coherent arithmetic $\NA$ (or $\A$) does not contradict this, since formulas in $\NA$ are not closed under negations. 
\end{remark}

\paragraph*{Church's thesis in arithmetic}\label{subsec:churchthesis}

With the G\"odel coding in hand, we can now finish our argument from the beginning of this section, showing that Church's thesis holds for $\Nb$:

\begin{theorem}[Church's thesis for arithmetic]\label{thm:church}
  There exists a $\Sigma_1$-definable predicate $T\subseteq\Nb^3$, satisfying the following condition:
  \[ \fa f{\Nb^\Nb} \ex e{\Nb} \fa x{\Nb} T(e,x,fx). \]
\end{theorem}
\begin{proof}
  We take $T(e,x,y)$ to be defined as follows,
  \[ T(e,x,y) \coloneq \ass{\tau(\subst(\subst(e,\gn{\ms x},\gn x),\gn{\ms y},\gn y))}. \]
  Note the difference between $\ms x$, which is a \emph{formal variable}, and $x\in\Nb$, which we treat as a \emph{constant} in the theory $\NA$; similarly for $\ms y$ and $y$. Intuitively, it treats $e$ as (the code of) a formula with two free variables $\ms x,\ms y$, and states $e(x,y)$ is true in $\Nb$. By construction, $T$ is $\Sigma_1$-definable. Now take an arbitrary function $f \colon \Nb \to \Nb$. By \AxiomDCA{}, it is defined by some provably functional formula $\varphi(\ms x,\ms y)$ in $\NA$, thus we have
  \[ T(\gn{\varphi},x,y) \eff \ass{\tau(\gn{\varphi(x,y)})} \eff \ass{\varphi(x,y)} \eff fx = y. \]
  In particular, the first equivalence holds by definition of $T$ and the substitution operator $\subst$. This shows indeed the Church's thesis holds.
\end{proof}

\begin{remark}[Comparison with the usual Church's thesis]
  Here we can make a useful comparison with the content of the usual Church's thesis in computability: 
  \begin{enumerate}
    \item In computability, Church's thesis states that computable functions are computed by Turing machines; in synthetic computability, all functions are computable, and so every function will be defined by a Turing machine. Here in the classifying topos $\Set[\A]$ of arithmetic, \AxiomDCA{} implies that every function is \emph{definable} by a formula.
    \item Both Turing machines and formulas are in some sense \emph{syntactic objects}: the former are specified by a finite number of states and a fixed set of rules; the latter are specified by a language and axioms. In particular, the crucial point here is that both Turing machines and formulas can be \emph{coded} by natural numbers, which, together with (1) above, implies that certain functions between natural numbers can be coded by numbers themselves.
    \item In both cases there is a \emph{subquotient} involved. In the case of computability, an arbitrary Turing machine may not compute a total function, while two different Turing machines can compute the same function. In the case of arithmetic in $\Set[\A]$, not every formula is provably functional, and two different formulas may define the same function since by definition the set $\mc C[\NA](\top(\ms x),\top(\ms x))$ is defined up to \emph{provable equivalence} in $\NA$.
  \end{enumerate}
\end{remark}

\section{Dominance of definability}\label{sec:dominanceofdefinable}

The goal of this section is to construct a \emph{dominance} $\Sigma$ in the sense of Rosolini~\cite{rosolini1986continuity}, which intuitively classifies \emph{definable} propositions. Though \emph{a priori} the dominance $\Sigma$ will be defined by completely different means, we will see in that it can equivalently be described as the dominance of \emph{$\Nb$-semi-decidable} propositions (\cref{prop:definablearesemi-decidale}). This way, the construction of the dominance $\Sigma$ is completely similar to the construction of the \emph{Rosolini dominance} used in synthetic computability~\cite{bauer_first_2006} and domain theory~\cite{rosolini1986continuity}. We will furthermore show that $\Sigma$ satisfies the \emph{enumerability axiom}, \emph{i.e.}\ there exists a surjection $\Nb \surj \Sigma^{\Nb}$ (\cref{thm:sigmalawverefixedpoint}), which is a crucial axiom in synthetic computability theory~\cite{bauer_first_2006}.

\paragraph*{The dominance of definable propositions}

Intuitively, $\Sigma \subseteq \Omega$ contains those propositions that are definable in $\NA$. Let $0$ denote the empty context, and thus $\Phi_0$ is the definable subsets of $\Nb$ enumerating \emph{sentences} in $\NA$.

\begin{definition}[The dominance of definable propositions]\label{def:dominanceofdefinableprop}
   Let $\Sigma \subseteq \Omega$ be defined as follows: for any $p\in\Omega$,
  \[ p \in \Sigma \coloneq \ex e{\Phi_0} p = \ass{\tau(e)}. \]
\end{definition}

We call a proposition \emph{$\Sigma$-open} if it belongs to $\Sigma$. More generally, an embedding $Y \subseteq X$ is said to be \emph{$\Sigma$-open} when it is classified by $\Sigma$. We first observe that $\Sigma$-open propositions indeed coincide with the more na\"ive notion of \emph{definable propositions}:

\begin{lemma}\label{lem:definableareopen}
  A proposition $\Sigma$-open if and only if it is definable.
\end{lemma}
\begin{proof}
  Suppose $p$ is a definable proposition; then there is a closed formula $\varphi$ in $\NA$ such that $p = \ass{\varphi}$. This way, since $\varphi \eq \tau(\gn\varphi)$ in $\NA$, it follows that $p = \ass{\tau(\gn\varphi)}$, which shows $p$ is $\Sigma$-open.

  On the other hand, suppose $p$ is $\Sigma$-open, then there exists $e\in\Phi_0\subseteq\Nb$ such that $p = \ass{\tau(e)}$. This shows $p$ is defined by the closed formula $\tau(e)$ in $\NA$, thus is definable.
\end{proof}

Our first goal is to show that $\Sigma$ forms a dominance. By construction $\Sigma$ is closed under both finite meets and finite joins in $\Omega$, since $\Phi_0$ has the operators $\fland$ and $\dot{\vee}$, and they are preserved by the truth predicate $\tau$ (\emph{cf.}\ \cref{rem:truthpredTarski}). Hence, it suffices to show $\Sigma$ is closed under dependent sums. For this, we provide a more general classification of $\Sigma$-open subsets:

\begin{proposition}\label{belongsigmadefnable}
  Let $X$ be a definable subset of $\Nb$. A subset $S \subseteq X$ is $\Sigma$-open if and only if $S$ is a definable subset of $X$.
\end{proposition}
\begin{proof}
  By assumption, $X \cong \ass{\varphi}$ for some formula $\varphi(\ms x)$ in $\NA$. 
  
  If $S$ is a definable subset of $X$, then there exists some formula $\psi(\ms x)$ in $\NA$ such that $\psi \vdash_{\ms x}\varphi$ is provable in $\NA$. Thus we may construct a map $c_S \colon X \to \Sigma$ by stipulating 
  \[ c_S(x) \coloneq \ass{\psi(x)}. \]
  Note that $c_S$ lands in $\Sigma$ by \cref{lem:definableareopen}, and $c_S$ classifies the inclusion $S \subseteq X$ by construction. Thus, this shows $S \subseteq X$ is $\Sigma$-open.
  
  On the other hand, suppose $S \subseteq X$ is $\Sigma$-open. This means that 
  \[ \fa xX \ex{e}{\Phi_0} x\in S \eff \ass{\tau(e)}. \]
  Since $X$ is definable, by (LC) we can find a partition $\set{X_i = \ass{\varphi_i}}_{i\in m}$ of definable subsets such that $X = \bigcup_{i\in m}X_i$; over each $X_i$, we can assume there is a function $f_i \colon X_i \to \Phi_0$ that 
  \[ \fa x{X_i} x\in S \eff \ass{\tau(f_ix)}. \]
  By \AxiomDCA, since both $X_i$ and $\Phi_0$ are definable, the function $f_i$ is furthermore definable by a provably functional relation $\theta_i$. Then we claim we can define $S$ as follows in $\NA$,
  \[ \bigvee_{i\in m} \varphi_i(\ms x) \wedge \exists \ms y.\,\theta_i(\ms x,\ms y) \wedge \tau(\ms y). \]
  Indeed, by construction for any $x\in X$,
  \begin{align*}
    &x \in \ass{\bigvee_{i\in m} \varphi_i(\ms x) \wedge \exists \ms y.\,\theta_i(\ms x,\ms y) \wedge \tau(\ms y)} \\
    &\quad\eff \bigvee_{i\in m} x\in X_i \wedge \ass{\tau(f_ix)} \\
    &\quad\eff x \in S
  \end{align*}
  This shows that $S$ is a definable subset of $X$.
\end{proof}

\begin{corollary}\label{cor:defdominance}
  $\Sigma$ forms a dominance closed under finite joins.
\end{corollary}
\begin{proof}
  We have mentioned that $\Sigma$ is closed under finite joins. \cref{belongsigmadefnable} implies that $\Sigma$-open subsets of $\Nb$ (or $1$) are transitive, which implies that $\Sigma$ forms a dominance.
\end{proof}

\paragraph*{The enumerability axiom}

Our next goal is to show that $\Sigma$-open subsets of $\Nb$ are enumerated by $\Nb$ itself, which implies $\Sigma$ is a \emph{Lawvere fixed-point object}; as mentioned in \cref{sec:intro}, this is the first known non-trivial example of a Lawvere fixed-point object in a sheaf topos (\emph{cf.}\ Bauer~\cite{bauer2026laugh}).

\begin{theorem}[The definable subsets of $\Nb$ are $\Nb$-enumerable]\label{thm:sigmalawverefixedpoint}
  There is a surjection $\Nb \surj \Sigma^\Nb$.
\end{theorem}
\begin{proof}
  Recall that $\Phi_1$ is the definable set of codes of formulas with a free variable $\ms x$. We construct a surjection $q \colon \Phi_1 \surj \Sigma^\Nb$ as below,
  \[ q(e) \coloneq \ld x{\Nb} \ass{\tau(\subst(e,\gn{\ms x},\gn{x}))}. \]
  By \cref{belongsigmadefnable}, a $\Sigma$-open subset $S \subseteq \Nb$ is definable by some $\varphi(\ms x)$, such that for $x\in \Nb$, 
  \[ x\in S \eff \ass{\varphi(x)}. \]
  By construction, $\gn{\varphi(\ms x)}\in\Phi_1$, and for any $x\in \Nb$ we have
  \[ q(\gn{\varphi(\ms x)})(x) = \ass{\tau(\subst(\gn{\varphi},\gn{\ms x},\gn x))} = \ass{\tau(\gn{\varphi(x)})} = \ass{\varphi(x)} = x\in S. \]
  This shows $S$ lies in the image of $q$. Furthermore, as mentioned in \cref{subsec:godelcoding}, $\Phi_1$ is a complemented subset of $\Nb$, hence is a retract of $\Nb$. Thus there is a quotient $\Nb \surj \Sigma^\Nb$. 
\end{proof}

\begin{corollary}[Diagonalisation]\label{cor:sigmafixedpoint}
  $\Sigma$ has the fixed-point property. In particular, $2 \subsetneq \Sigma \subsetneq \Omega$.
\end{corollary}
\begin{proof}
  The surjection $\Nb \surj \Sigma^{\Nb}$ makes $\Sigma$ a \emph{Lawvere fixed-point object} (\emph{cf.}\ Lawvere~\cite{lawvere_diagonal_1969}), and thus $\Sigma$ has the fixed-point property. Since both $2$ and $\Omega$ do not have the fixed-point property, the inclusions $2 \subseteq \Sigma \subseteq \Omega$ cannot be isomorphisms.
\end{proof}

\begin{remark}[G\"odel's diagonal lemma]
  In some sense, \cref{cor:sigmafixedpoint} can be seen as a categorical formulation of G\"odel's diagonal lemma, which produces fixed-points of formulas. We will see in \cref{sec:ca-lob} that the fixed-point property of $\Sigma$ is crucial for establishing \emph{strong L\"ob induction}.
\end{remark}

\begin{corollary}[Connectivity of the dominance]
  $\Sigma$ is connected: any map $\Sigma \to 2$ is constant.
\end{corollary}
\begin{proof}
  Suppose we have a map $f \colon \Sigma \to 2$. To show $f$ is constant, take $p,q\in\Sigma$, and define a function $g \colon \Sigma \to \Sigma$ as follows,
  \[ g(r) \coloneq
  \begin{cases}
    q & f(r) = f(p) \\
    p & f(r) \neq f(p)
  \end{cases}
  \]
  This is well-defined since $f$ lands in $2$. Now by \cref{cor:sigmafixedpoint}, $g$ has a fixed-point, which we may denote as $r$. If $f(r) = f(p)$, then $r = g(r) = q$, implying that $f(q) = f(r) = f(p)$. On the other hand, if $f(r) \neq f(p)$, then $r = p$, contradiction. Hence, we must have $f(p) = f(q)$, \emph{i.e.}\ $f$ is constant.
\end{proof}

\paragraph*{Semi-decidable propositions}

To better compare with the setting of synthetic computability, at the end of this section we will provide an alternative description of $\Sigma$. Recall from Bauer~\cite{bauer_first_2006} that, in the context of computability, one often takes the Rosolini dominance $\Sigma_{\mr{s.d.}}$ of \emph{semi-decidable propositions},
\[ \Sigma_{\mr{s.d.}} \coloneq \scomp{p\in\Omega}{\ex f{2^\N} p = \ex{n}{\N}fn = 0}. \]
The dominance $\Sigma$ of definable propositions in the context of arithmetic can also be written of the \emph{same form}, with the natural numbers $\N$ replaced by the generic $\A$-model $\Nb$:

\begin{proposition}[Definable propositions are $\Nb$-semi-decidable]\label{prop:definablearesemi-decidale}
  For any $p\in\Omega$,
  \[ p\in\Sigma \eff \ex{f}{2^{\Nb}} (p = \ex x{\Nb} fx = 0). \]
\end{proposition}
\begin{proof}
  For the only if direction, suppose $p = \ass{\varphi}$ is definable. By the normal form mentioned in \cref{rem:normalformincoharith}, we may assume $\varphi$ to be of the form $\exists\ms x.\,\psi(\ms x)$, where $\psi(\ms x)$ is $\Delta_0$, hence complemented. This way, we may construct the function $f \colon \Nb \to 2$ as 
  \[ f(x) \coloneq \ass{\qsi{\psi}(x)}, \]
  where $\qsi{\psi}$ is the complement of $\psi$. By construction $f$ lands in $2$, and indeed we have 
  \[ p \eff \ass{\exists\ms x.\,\psi(\ms x)} \eff \ex{x}{\Nb} \ass{\psi(\ms x)} \eff \ex{x}{\Nb} fx = 0. \]
  This shows that $p$ is $\Nb$-semi-decidable.

  For the if direction, note from \cref{exa:finitesetsdefinable} that any finite set is definable. In particular, a function $f \colon \Nb \to 2$ by \AxiomDCA{} is defined by a provably functional formula $\theta(\ms x,\ms y)$, which by the construction in \cref{exa:finitesetsdefinable} is equivalently a complemented formula $\varphi(\ms x)$, where we may define 
  \[ \varphi(\ms x) \coloneq \theta(\ms x,\mb 0). \]
  Now it suffices to observe that 
  \[ p \eff \ex x{\Nb} fx = 0 \eff \ex x{\Nb} \ass{\varphi(x)} \eff \ass{\exists\ms x.\,\varphi(\ms x)}. \]
  Hence, $p$ is definable and belongs to $\Sigma$.
\end{proof}

\begin{remark}
  From \cref{prop:definablearesemi-decidale}, one may alternatively show that $\Sigma$ forms a dominance by applying the same argument as Rosolini~\cite[Prop.~5.2.1]{rosolini1986continuity}; recall that this proof uses countable choice; for us $\Nb$ is indeed projective as shown in \cref{cor:Nbisprojective}, which again requires \AxiomLC.
\end{remark}

With this in mind, we can show that $\Sigma$ is closed under joins indexed by $\Nb$:

\begin{proposition}[Definable propositions are closed under $\Nb$-enumerable joins]\label{prop:Nbjoinclosure}
  $\Sigma$ are closed under joins in $\Nb$, in the sense that for any $p \colon \Nb \to \Sigma$, the join $\bigvee_{x\in\Nb}p_x$ belongs to $\Sigma$.
\end{proposition}
\begin{proof}
  By \cref{cor:Nbisprojective}, $\Nb$ is projective, thus given $p \colon \Nb \to \Sigma$ we can find a function $f \colon \Nb \to 2^\Nb$, or equivalently $f \colon \Nb \times \Nb \to 2$, such that for any $x\in\Nb$,
  \[ p_x \eff \ex{y}{\Nb} f(x,y) = 0. \]
  Notice that the usual pairing functions are primitive recursive, thus we have an isomorphism $\pair{\mb{fst},\mb{snd}} \colon \Nb \cong \Nb \times \Nb$. This then implies that
  \[ \bigvee_{x\in\Nb} p_x \eff \ex{x}{\Nb} \ex{y}{\Nb} f(x,y) = 0 \eff \ex z{\Nb} f(\mb{fst}\,z,\mb{snd}\,z) = 0. \]
  By \cref{prop:definablearesemi-decidale} again, it follows that $\bigvee_{x\in\Nb}p_x\in\Sigma$. 
\end{proof}

\begin{remark}[Dominances in arithmetic and in computability]\label{rem:dominanceinariandcomp}
  It should be clear now from \cref{prop:definablearesemi-decidale} that the dominance of definable propositions, though appearing to be quite distant from the dominance of semi-decidable propositions in synthetic computability, are indeed quite intimately related. Even without \cref{prop:definablearesemi-decidale}, we may also observe that, in the context of computability, a subset is semi-decidable if and only if it is the projection set of a decidable set, \emph{i.e.}\ it is equivalent to the existential quantification of a complemented subset (\emph{cf.}\ Bauer~\cite[Thm.~3.12 \& Prop.~3.13]{bauer_first_2006}). On the other hand, definability in $\NA$ is of a similar form: by the normal form result (\emph{cf.}\ \cref{rem:normalformincoharith}), every formula in $\NA$ is equivalent to one of the form $\exists\ms x.\,\varphi$, where $\varphi$ is $\Delta_0$, hence \emph{complemented}. Thus definable subsets will also be projections of a complemented subset, and this is essentially reflected in the proof of \cref{prop:definablearesemi-decidale}. 
  
  The only difference here is that, \emph{a priori}, not all complemented subsets of $\Nb$ are \emph{$\Delta_0$-definable}. Since $2$ is definable, by \AxiomDCA{} a complemented subset $S\in 2^\Nb$ is indeed definable by some formula $\varphi(\ms x)$, which has a complement $\qsi{\varphi}(\ms x)$ in $\NA$. However, such a formula $\varphi(\ms x)$, with itself and its complement both belong to $\Sigma_1$, is called $\Delta_1$, which is a much larger class than $\Delta_0$-formulas.
\end{remark}

\section{Formal provability and L\"ob induction}\label{sec:ca-lob}

At this stage, it should be clear now that many developments of synthetic computability can be similarly developed in our context of arithmetic, with the natural numbers object $\N$ replaced by the generic model $\Nb$. 

However, another perspective of arithmetic, which is that of \emph{formal provability}, has no obvious counterpart in computability. In this section we will develop formal provability in our framework and deliver a \emph{L\"ob induction principle} on the dominance $\Sigma$. These results will later be used in \cref{sec:ariandcomp} to show some of the differences between the framework of synthetic computability and our context of arithmetic.

One of the main technical construction of G\"odel for his famous incompleteness result~\cite{godel_uber_1931} is the formalisation of \emph{provability}. This results in a \emph{provability predicate} $\rho(\ms x)$, which states that there exists (the code of) a formal proof of some formula. For our purpose we will use a binary variant on this, since the notion of provability in a coherent theory is on \emph{sequents}. In particular, we assume a standard formalisation of the provability predicate $\rho(\ms x,\ms y)$ in $\NA$, where intuitively it states that the sequent $\ms x \vdash \ms y$ is provable in $\NA$. 

\begin{remark}[Construction of the provability predicate]\label{rem:formalisationofaxioms}
  We remark that the construction of the provability predicate $\rho$ for the theory $\NA$ is completely standard. The crucial point is that we can formalise the set of \emph{axioms} of $\NA$. By \cref{def:theoryofdiagram}, axioms in $\NA$ have two parts: those from $\A$ and the \emph{true} sentences of $\NA$ in $\Nb$. The first part has a standard formalisation, since the axioms of $\A$ is primitive recursive. However, the formalisation of the second part does relies on the existence of the truth predicate. Hence, axioms in $\NA$ can be formalised as the following disjunction,
  \[ \alpha_{\Nb \ltimes \A}(\ms x) \coloneq \alpha_{\A}(\ms x) \vee \tau(\ms x), \]
  where $\alpha_{\A}(\ms x)$ is the formalisation of \emph{axioms} in $\A$. From this, the remaining formalisation of the provability predicate $\rho$ is standard; we refer the reader to Hájek and Pudlák~\cite[\S I.4.(a)]{Hájek_Pudlák_2017} for more details.
\end{remark}

\begin{remark}[The difference between provability and formal provability]\label{rem:provabilityandformalprovability}
  Take any formulas $\varphi,\psi$ in $\NA$. The difference between the statement that $\NA \vdash (\varphi \vdash \psi)$, \emph{i.e.}\ the sequent $\varphi \vdash \psi$ is provable in $\NA$, and the formal provability $\rho(\gn{\varphi},\gn{\psi})$, or more precisely, its interpretation $\ass{\rho(\gn{\varphi},\gn{\psi})}$, is that the former can be seen as built by an external quantification over the actual natural numbers $\N$, since any actual proof has finite length; on the other hand, by construction the formal provability predicate $\rho$ is obtained by an existential quantifier in the language of $\NA$, thus its interpretation is then quantifying over the model $\Nb$. Hence, by \cref{prop:genericNbisnotN} we can see that the latter potentially contains more formal proofs than actual proofs. Hence, working in $\Set[\A]$ provides a cleaner explanation of the usual difference between provability and formal provability in meta-mathematics. Indeed, we will consistently refer to \emph{formal provability} when we intend to use the formal provability predicate $\rho$.
\end{remark}

Our first observation is that the provability predicate induces a \emph{bi-modality} on the dominance of definable propositions. Recall from \cref{lem:definableareopen} that there is a surjection $\Phi_0 \surj \Sigma$ that enumerates definable propositions. Then the provability predicate on sequents induces a binary operation on $\Sigma$ as well:

\begin{proposition}[Formalised provability on the dominance of definable propositions]\label{prop:sequentderivabilityoperator}
  The following map $\mu \colon \Sigma \times \Sigma \to \Sigma$ is well-defined,
  \[
  \begin{tikzcd}[column sep = 15ex]
    \Phi_0 \times \Phi_0 \ar[d, two heads] \ar[r, "{\pair{\varphi,\psi} \mapsto \rho(\gn{\varphi},\gn{\psi})}"] & \Phi_0 \ar[d, two heads] \\
    \Sigma \times \Sigma \ar[r, dashed, "\mu"'] & \Sigma
  \end{tikzcd}
  \]
\end{proposition}
\begin{proof}
  Take $p,q\in\Sigma$, and assume $p = \ass{\varphi}$ and $q = \ass{\psi}$ for some $\varphi,\psi\in\Phi_0$. The intended definition of $\mu(p,q)$ is then $\ass{\rho(\gn{\varphi},\gn{\psi})}$. We claim this is indeed independent from the choice of $\varphi$ and $\psi$. Indeed, suppose $p = \ass{\varphi'}$, then by \AxiomDCA, $\varphi$ and $\varphi'$ will be provably equivalent in $\NA$, thus $\rho(\gn{\varphi},\gn{\psi})$ will be provably equivalent to $\rho(\gn{\varphi'},\gn{\psi})$ as well, hence has the same interpretation. Similarly for $\psi$. This shows $\mu$ is well-defined.
\end{proof}

We may then define a \emph{provability modality} $\bx \colon \Sigma \to \Sigma$ as follows: for any $p\in\Sigma$,
\[ \bx p \coloneq \mu(1,p). \]
On any $p = \ass{\varphi}$, $\bx p$ computes to $\ass{\rho(\gn\top,\gn{\varphi})}$, which is the statement that $\varphi$ is formally provable in $\NA$. The main goal of this section is to show that the modality $\bx$ on $\Sigma$ satisfies \emph{strong L\"ob induction}. For this we first observe some elementary properties of the map $\mu$:

\begin{lemma}\label{lem:derivability}
  The operation $\mu \colon \Sigma \times \Sigma \to \Sigma$ satisfies the following properties:
  \begin{enumerate}
    \item\label{item:dc1} For any $p,q\in\Sigma$, $p \to q$ implies $\mu(p,q)$; in particular, $q \to \bx q$.
    \item\label{item:dc2} For any $p,q,r\in\Sigma$, $\mu(p,q) \wedge \mu(q,r)$ implies $\mu(p,r)$.
  \end{enumerate}
\end{lemma}
\begin{proof}
  For (1), let $p = \ass{\varphi}$ and $q = \ass{\psi}$. If $p \to q$, then by \AxiomDCA{} it means that the sequent $\varphi \vdash \psi$ is provable in $\NA$, hence there is also a formalised proof. This shows $\mu(p,q)$ holds. The proof for (2) uses the fact that one can formally compose formal proofs in $\NA$ (\emph{cf.}\ Hájek and Pudlák~\cite[Lem.~III.2.17]{Hájek_Pudlák_2017}).
\end{proof}

\begin{theorem}[L\"ob induction]\label{thm:lob}
  $\bx$ on $\Sigma$ satisfies the strong L\"ob induction principle,
  \[ \fa p\Sigma (\bx p \to p) \to p. \]
\end{theorem}
\begin{proof}
  Let $p\in\Sigma$ satisfy $\bx p \to p$. By \cref{cor:sigmafixedpoint} $\Sigma$ has the fixed-point property, thus we may find a fixed-point of the map $q \mapsto \mu(q,p)$ on $\Sigma$, satisfying $q = \mu(q,p)$. We first show that $q \to p$ holds. Assume $q$, by \ref{item:dc1} in \cref{lem:derivability} we in particular have $\bx q$. Since $q = \mu(q,p)$, by \ref{item:dc2} in \cref{lem:derivability} we also have $\bx p $. By assumption $\bx p  \to p$, thus indeed $p$ holds. This shows $q \to p$, then by \ref{item:dc1} in \cref{lem:derivability} we have $\mu(q,p)$, which by construction of $q$ means we have $q$. This shows $p$ holds.
\end{proof}

\begin{remark}[Derivability conditions]\label{rem:derivabilityconditions}
  \cref{lem:derivability} can be seen as the counterpart of the \emph{derivability conditions} for classical provability logic (\emph{cf.}\ Hájek and Pudlák~\cite[Def.~III.2.16]{Hájek_Pudlák_2017}); \cref{thm:lob} then shows they imply strong L\"ob induction by using the fixed-point property of $\Sigma$, where traditionally one proves L\"ob's theorem by diagonalisation. 
\end{remark}

\begin{corollary}[The second incompleteness theorem]\label{cor:secondincomp}
  $\bx 0$ is $\dneg$-dense, and hence $0 < \bx 0$. 
\end{corollary}
\begin{proof}
  The fact that $\bx 0$ is $\dneg$-dense is a direct consequence of \cref{thm:lob} by taking $p\in\Sigma$ to be $0$. This in particular implies $0 \neq \bx 0$, hence $0 < \bx 0$. 
\end{proof}

\begin{remark}[First incompleteness from the second incompleteness]\label{rem:firstfromsecond}
  Notice that since $\A$ is not closed under negation, the usual technique of proving G\"odel's first incompleteness theorem, \emph{viz.}\ by finding a fixed-point of the negated provability predicate $\neg\rho(\ms x)$, does not apply here (\emph{cf.}\ \cref{rem:truthpredTarski}). Instead, here we present an argument based on the second incompleteness theorem: we can infer from \cref{cor:secondincomp} the strict inequalities $0 < \bx 0 < 1$ in the \emph{external} subobject lattice of $\Set[\A]$: we have seen $0 < \bx 0$ holds internally in $\Set[\A]$, thus must also be true externally since $\Set[\A]$ is non-degenerate; $\bx 0 < 1$ is due to the fact that if $\bx 0 = 1$, \emph{viz.}\ $\rho(\gn{\top},\gn{\bot})$ is provable, then as $\N$ is a model of $\A$ this would generate an actual proof of $\bot$ in $\A$, contradicting to the fact that $\A$ is consistent. This way, we have also deduced the first incompleteness theorem, \emph{i.e.}\ in $\A$ there is a sentence that is neither provable nor refutable.

  We emphasis here that though $0 < \bx 0$ holds internally in $\Set[\A]$ as seen in \cref{cor:secondincomp}, $\bx 0 < 1$, or equivalently $\bx 0 \neq 1$, \emph{cannot} hold internally in $\Set[\A]$; in fact, $\Set[\A]$ \emph{refutes} it: the internal statement $\bx 0 \neq 1$ is equivalent to $\neg\bx 0$, which as we have seen is equivalent to $0$. This more clearly shows that the second incompleteness theorem is an \emph{internal} fact, while the first incompleteness theorem is an \emph{external} fact; for more philosophical texts on the distinction between the two results, we refer the reader to the introductions of Feferman~\cite{feferman_arithmetization_1960}, Halbach and Visser~\cite{halbach2014self}, and Grabmayr \emph{et al.}~\cite{grabmayr_varieties_2023}. 
\end{remark}

\begin{remark}[A refined understanding of the first incompleteness theorem]
  However, notice that the sentence $\bx 0$ we have constructed as a sentence not provable nor refutable in $\A$ does not fit into the usual formulation of the first incompleteness theorem, \emph{i.e.}\ ``there exists a true but unprovable sentence''.

  In fact, it is shown by Ye~\cite{ye-categorical-2026} via the initiality of $\mc C[\A]$ and a glueing argument that \emph{provability of sentences} in $\A$ coincides with \emph{truth} in $\Set$, \emph{i.e.}\ a sentence (closed formula) $\varphi$ in $\A$ is provable if and only if it is valid in the external natural numbers $\N$. Hence, in this sense, there is no true but unprovable formula in $\A$. This is also well-known in classical meta-theory on arithmetic, and it is called \emph{$\Sigma_1$-completeness} (\emph{cf.}\ Hájek and Pudlák~\cite[Thm.~I.1.8]{Hájek_Pudlák_2017}). The example $\bx 0$ we have found is of course not true; indeed, it is \emph{false}. Hence, the more appropriate formulation of first incompleteness result for the coherent arithmetic $\A$ should be that there exists a \emph{false but non-refutable sentence}.
\end{remark}

\begin{remark}[A refined understanding of the second incompleteness theorem]
  From another perspective, we can also say that the second incompleteness theorem states the unprovability of a true but unprovable \emph{sequent}, \emph{viz.}\ $\rho(\gn{\top},\gn{\bot}) \vdash \bot$, which can be seen as the formalisation of the consistency of $\A$. Assuming $\A$ is consistent, this sequent is indeed true, since there is no actual proof of the sequent $\top \vdash \bot$ in $\A$. However, the unprovability of this sequent can be understood as that $\A$ sees the possibility of a \emph{formal proof} of $\bot$: internally in $\Set[\A]$ it should see the consistency of both $\A$ and $\NA$, since $\Nb$ is a model of both theories; however, we have mentioned in \cref{rem:provabilityandformalprovability} that the formalisation $\rho$ of provability quantifies over not the actual natural numbers $\N$ but the generic $\A$-model $\Nb$, thus the second incompleteness essentially states that it is possible to have a formal proof of falsum $\bot$, without affecting the consistency of $\A$.
\end{remark}

\section{The difference between computability and arithmetic}\label{sec:ariandcomp}

In this section we also discuss some of the main differences between the setup of synthetic computability and our context of arithmetic. We start by considering \emph{Markov's principle}.

\paragraph*{Markov's principle and Post's theorem}\label{subsec:post}

In classical computability theory, Post's theorem states that if both a subset and its complement of natural numbers are semi-decidable, then they are in fact decidable. This depends on \emph{Markov's principle} (\emph{cf.}\ Bauer~\cite[\S3.5]{bauer_first_2006}). In our context, via \cref{prop:definablearesemi-decidale}, the following are equivalent (\emph{cf.}\ Bauer~\cite[Prop.~3.17]{bauer_first_2006}):
\begin{enumerate}
  \item \emph{Markov's principle} for $\Nb$: for any $f \colon \Nb \to 2$,
  \[ \neg(\fa x{\Nb} fx = 0) \to \ex x{\Nb} fx = 1. \]
  \item Definable propositions are $\dneg$-closed, \emph{viz.}\ $\Sigma \subseteq \Omega_{\dneg}$.
\end{enumerate}
In particular, the two equivalent conditions implies \emph{Post's theorem}: for any $p\in\Omega$,
\[ p \in \Sigma \wedge \neg p \in \Sigma \to p \in 2. \]
However, this \emph{fails} in our example of arithmetic. One way to see this is indeed through the second incompleteness theorem:

\begin{proposition}\label{prop:failureofpost}
  Post's theorem implies $\bx 0$, and therefore does not hold in $\Set[\A]$.
\end{proposition}
\begin{proof}
  By construction $\bx 0 \in \Sigma$. By \cref{cor:secondincomp} we know that $\neg\bx 0 = 0$, hence it also belongs to $\Sigma$ as well. If Post's theorem holds, $\bx 0$ is either true or false. It cannot be false, since $\neg\bx 0$ is false. Hence, it must be true. But $\bx 0 = 1$ in $\Set[\A]$ implies $\A$ is inconsistent, which is absurd.
\end{proof}

\begin{remark}[Failure of Markov's principle]\label{rem:failureofmarkov}
  \cref{prop:failureofpost} in particular implies that Markov's principle for $\Nb$ cannot hold in $\Set[\A]$. Intuitively, as we have mentioned in the proof of \cref{prop:definablearesemi-decidale}, a map $f \colon \Nb \to 2$ corresponds to a complemented, definable subset $X = \ass{\varphi(\ms x)}$ of $\Nb$. However, Markov's principle asks to compute the \emph{unbounded} universal quantifier $\forall x\!\in\! X$, which cannot be reduced by \AxiomDCA{} since $\forall\ms x.\,\varphi(\ms x)$ is \emph{not} a formula in $\NA$. However, one might wonder what will happen if we work in the classifying topos of a \emph{classical} arithmetic theory, say Peano arithmetic $\mbb{PA}$. We will briefly talk about this possibility in \cref{subsec:classicalarithmetic}.
\end{remark}

\paragraph*{Phoa's principle}

Another important technical tool in both synthetic computability and synthetic domain theory is Phoa's principle, which states that every endomorphism on $\Sigma$ is monotone and determined by its action on $\{0,1\}$. However, this turns out not to be the case, again by our developments in \cref{sec:ca-lob}:

\begin{proposition}\label{prop:failofphoa}
  Phoa's principle does not hold in $\Set[\A]$.
\end{proposition}
\begin{proof}
  Recall from \cref{prop:sequentderivabilityoperator} there is a binary operator $\mu \colon \Sigma \times \Sigma \to \Sigma$, representing the formal provability of a sequent in $\NA$. Now consider the map $f \colon \Sigma \to \Sigma$ defined by 
  \[ f(p) \coloneq \mu(p,0). \]
  By construction, $f(0) = \mu(0,0) = 1$, since $\mu(0,0)$ is the definable proposition $\ass{\rho(\gn\bot,\gn\bot)}$, and the sequent $\bot \vdash \bot$ is (formally) provable. On the other hand, by construction $f(1) = \bx 0$, which by \cref{rem:firstfromsecond} externally is strictly smaller than $1$ in the subobject lattice of $\Set[\A]$. This shows that $f$ is not monotone.
\end{proof}

\section{Discussion and related works}

\paragraph*{Working with a classical arithmetic theory}\label{subsec:classicalarithmetic}

The coherent arithmetic $\A$ we have used in this paper is the $\Sigma_1$-fragment of $I\Sigma_1$. In fact, from a structural perspective, the development will also work with the coherent theory $\A_n$, which can be viewed as the $\Sigma_n$-fragment of $I\Sigma_n$ (or even the $\Sigma_n$ fragment of $I\Sigma_m$ for any $n \ge m \ge 1$). This is due to the fact that the development of G\"odel coding only requires the $\Sigma_1$-fragment of $I\Sigma_1$; and for any $n$, the truth predicates $\tau_n$ for $\Sigma_n$-formulas for any $n$ is $\Sigma_n$-definable, and their properties are in fact provable already in $I\Sigma_1$ (\emph{cf.}\ Hájek and Pudlák~\cite[\S I.1.(d)]{Hájek_Pudlák_2017}). Hence, essentially nothing will change, except that we will see more complex complemented subsets of the generic model $\Nb$. 

However, there will be a ``phase change'' when we work with a fully fledged classical theory of arithmetic, say Peano arithmetic $\PA$. Notice that even though $\PA$ is a classical theory, this does \emph{not} imply its classifying topos $\Set[\PA]$ is \emph{Boolean}. Hence, we will still be working with a constructive meta-theory when we develop internally in $\Set[\PA]$. 

The first difference we are going to notice is that there is now \emph{no truth predicate} for $\PA$ or $\NPA$, due to Tarski's undefinability of truth (\emph{cf.}\ \cref{rem:truthpredTarski}). However, what we have is a \emph{family} of truth predicates $\tau_n(\ms x)$ for each $n\in\N$, each acting as a partial truth predicate for $\Sigma_n$-formulas. Every formula in $\PA$ is provably equivalent to a $\Sigma_n$-formula for some $n\in\N$, thus this parametrised family eventually covers all possible formulas. In this case, the Church's thesis will look slightly different:

\begin{theorem}[Church's thesis for $\PA$]\label{thm:churchforPA}
  In $\Set[\PA]$, there is a family of \emph{complemented} predicates $\set{T_n}_{n\in\N}$ such that 
  \[ \fa f{\Nb^\Nb} \ex e{\Nb} \fa x{\Nb} \ex{n}{\N} T_n(e,x,fx). \]
\end{theorem}
\begin{proof}
  The construction of $T_n$ is similar to the proof of \cref{thm:church}, which replaces $\tau$ by $\tau_n$. Since each $\tau_n$ is a formula in $\NPA$, it has a complement, thus $T_n$ will be complemented. The claim now holds by \AxiomDCA{} for $\PA$, since every map $f \colon \Nb \to \Nb$ is definable by some formula in $\NPA$, which is $\Sigma_n$ for some $n\in\N$. 
\end{proof}

We mention that it is \emph{not} possible to make the most inner existential quantification in \cref{thm:churchforPA} over the generic model $\Nb$ instead, due to the lack of a uniform truth predicate.

On the other hand, since every formula in $\NPA$ is \emph{complemented}, the dominance of definable propositions will simply be $2$ in this case. In particular, this means for $\PA$, $2^\Nb$ \emph{fails} to be $\Nb$-enumerable, since $2$ cannot be a Lawvere fixed-point object. This may appear surprising given our current development, since by construction the exponential $2^\Nb$ still intuitively defines the set of definable subsets of $\Nb$, which should be coded by $\NPA$ formulas. However, looking back at the proof of \cref{thm:sigmalawverefixedpoint}, we realise that to define the surjection $\Phi_1 \surj \Sigma^\Nb$ that takes the code of a formula to the subset it defines, the use of the \emph{truth predicate} is indispensable! Thus, again without a truth predicate for $\NPA$, there is no way to transform the code of a formula to the subset it defines.

The non-existence of a truth predicate has more severe consequences. There cannot be a provability predicate \emph{internally} in $\Set[\PA]$. In particular, there cannot be an internal modality $\bx \colon 2 \to 2$ on the dominance of definable propositions in $\Set[\PA]$ satisfying the usual properties of provability! This is not hard to see from the outset: a provability predicate must preserve the top element, and by L\"ob's theorem $\bx 0$ cannot be $0$ itself, hence must be $1$. This shows that such a provability predicate, if exists, must be the constant function on $1$, which is absurd. 

Hence, our development signifies an important \emph{structural} difference between those arithmetic theories that admit a truth predicate, and those that do not. We mention that similar distinction has also been observed by Ramesh~\cite{ramesh2023introspective}, where the initial arithmetic pretopos (\emph{cf.}~\cref{rem:arith-universe}) admits a so-called \emph{introspective theory}; while Peano arithmetic does not, and only forms a more complicated structure termed \emph{geminal categories}, which roughly speaking is a countable union of introspective theories, similar in spirit to the appearance of the existential quantification over $\N$ in \cref{thm:churchforPA}. Though having taken a quite different approach, part of the initiative of this work is to explain the \emph{L\"ob property} for introspective theories proven in \emph{loc.\ cit.} Our version of the strong L\"ob property (\cref{thm:lob}) is at least \emph{a priori} stronger, as it is an \emph{internal property} in the classifying topos, rather than stated as an external principle. In future work, it would be interesting to interpret the work on introspective theories in light of classifying topoi over coherent categories and their associated definability principle. This will help to further dissect the structure of L\"ob induction.

\paragraph*{Relation to the generalised Nullstellensatz of geometric theories}

In the widely circulated but unpublished note by Blechschmidt~\cite{blechschmidt_general_2020}, the duality principle for Horn theories, also known as synthetic quasi-coherence, is derived, along with a generalised \emph{Nullstellensatz} principle for geometric theories. For any geometric theory $\T$, in the classifying topos $\Set[\T]$ one can similarly define the internal geometric diagram theory $\VT$ as in \cref{def:theoryofdiagram}, and the Nullstellensatz principle states the following:
\begin{quote}
  For any geometric$^\star$ sequent $\sigma$ of $\VT$, we have $\VT \vdash \sigma$ if and only if $V_\T \models \sigma$.
\end{quote}
However, the caveat here is that the term ``geometric$^\star$ sequent'' is not entirely well-defined as an internal concept: it intuitively refers to those sequents where each disjunction is indexed by a \emph{locally constant} set, instead of all internal sets; and as mentioned in \emph{loc.\ cit.}\ when unrestricted, this principle cannot hold. But no precise formulation of this notion of locally constant sheaves is currently available in the internal logic.

Instead, from the definability principle of coherent theories, we can indeed obtain the following restricted form of Nullstellensatz for coherent theories:

\begin{theorem}[Nullstellensatz for coherent theories]
  Let $\T$ be a coherent theory. It holds internally in $\Set[\T]$ that for any coherent sequent $\sigma$ of $\VT$,
  \[ \VT \vdash \sigma \eff V_\T \models \sigma. \]
\end{theorem}
\begin{proof}
  A coherent sequent $\sigma$ is of the form $\varphi(\ovs x) \vdash \psi(\ovs x)$. By \cref{thm:sqcforcoherent}, the diagram on the left below has a factorisation in $\mc C[\VT]$, \emph{i.e.}\ $\VT \vdash \sigma$, if and only if the diagram on the right below has a factorisation in $\mc S$, \emph{i.e.}\ $V_\T$ models $\sigma$,
  \[
  \begin{tikzcd}[column sep = small]
    {\varphi(\ovs x)} && {\psi(\ovs x)} \\
    & {\top(\ovs x)}
    \arrow[dashed, hook, from=1-1, to=1-3]
    \arrow[hook, from=1-1, to=2-2]
    \arrow[hook, from=1-3, to=2-2]
  \end{tikzcd} \qquad 
  \begin{tikzcd}[column sep = small]
    {\ass{\varphi(\ovs x)}} && {\ass{\psi(\ovs x)}} \\
    & {\ass{\top(\ovs x)}}
    \arrow[dashed, hook, from=1-1, to=1-3]
    \arrow[hook, from=1-1, to=2-2]
    \arrow[hook, from=1-3, to=2-2]
  \end{tikzcd}
  \]
  This proves the desired claim.
\end{proof}

It is then also clear that our definability principle is more general than the Nullstellensatz result above, since the former not only classifies factorisations of monomorphisms, but arbitrary functions between internally definable sets. It remains to see whether we can extend the definability principle of coherent theories to other more generally defined geometric theories, without running into the problem of defining locally constant sheaves.

\bibliography{mybib}

\appendix

\end{document}